\documentclass{ifacconf}

\usepackage{natbib}
\usepackage{amsmath,amssymb}
\usepackage{graphicx}
\usepackage{url}

\newcommand{\real}{\mathbb{R}}
\newcommand{\complex}{\mathbb{C}}
\newcommand{\mcH}{\mathcal{H}}
\newcommand{\mcS}{\mathcal{S}}
\newcommand{\mcN}{\mathcal{N}}
\newcommand{\grad}{\nabla}
\newcommand{\lmin}{\lambda_{\min}}
\newcommand{\imag}{\mathrm{i}}
\renewcommand{\Re}{\operatorname{Re}}
\renewcommand{\Im}{\operatorname{Im}}
\newcommand{\until}[1]{\{1,\dots,#1\}}

\newcommand{\eps}{\varepsilon}
\newcommand{\map}[3]{#1\colon#2\to#3}

\usepackage{mathtools}
\usepackage{xcolor}

\usepackage[prependcaption,colorinlistoftodos]{todonotes}

\begin{document}
\begin{frontmatter}

\title{Absolute contractivity of dissipative Hamiltonian
  systems\thanksref{footnoteinfo}}

\thanks[footnoteinfo]{This work was supported in part by AFOSR grant
  FA9550-22-1-0059 and ARO MURI grant W911NF-24-1-0228.}

\author[TCRDL]{Ryotaro Shima}
\author[UCSB]{Francesco Bullo}

\address[TCRDL]{Toyota Central R\&D Labs., Inc., Yokomichi 41-1, Nagakute, Aichi 480-1192, Japan (e-mail: ryotaro.shima@mosk.tytlabs.co.jp).}
\address[UCSB]{Department of Mechanical Engineering and Center for
  Control, Dynamical Systems, and Computation, University of California,
  Santa Barbara, CA 93106-5070, USA (e-mail: bullo@ucsb.edu).}

\begin{abstract}
  We study the weighted gradient dynamics $\dot x=F\grad\mcH(x)$, which include preconditioned gradient flows and the dissipative Hamiltonian systems $\dot x=(J-R)\grad\mcH(x)$, and ask when a single constant quadratic metric certifies strong contraction with a prescribed rate for every strongly convex and smooth cost.
  Viewing the dynamics as a Lur'e system in feedback with an incrementally sector-bounded gradient, we prove by the lossless S-procedure that a linear matrix inequality is necessary as well as sufficient for the absolute contractivity of the system.
  We then characterize the optimal certified rate in the frequency domain, show that a common metric exists only if the spectrum of the weight lies in a sector determined by the condition number, and compute optimal metrics and rates in closed form for normal, symmetric, and commuting dissipative Hamiltonian weights.
  For $R=I_n$, the obtained formula shows that the interconnection matrix strictly lowers the certified rate.
\end{abstract}


\end{frontmatter}

\section{Introduction}

\emph{Problem and motivation.}  We consider the \emph{weighted gradient
dynamics}
\begin{equation}\label{eq:wg}
  \dot x=F\grad\mcH(x),\qquad x\in\real^n,
\end{equation}
with a nonzero constant \emph{weight} $F\in\real^{n\times n}$ and a continuously
differentiable \emph{cost} $\mcH$ that is $\nu$-strongly convex and
$\ell$-smooth, with $0<\nu<\ell$.  For $F=-I_n$, \eqref{eq:wg} is the
gradient flow of $\mcH$; for $F=F^\top\prec0$, it is a
preconditioned gradient flow; and for $F=J-R$, with $J^\top=-J$ and
$R=R^\top\succeq0$, it is the input-free port-Hamiltonian system with
Hamiltonian $\mcH$, interconnection matrix $J$, and dissipation matrix
$R$~\citep{AJvdS:99}.

Contraction theory~\citep{WL-JJES:98,FB:26-CTDS} studies the exponential
convergence of all trajectories toward each other.  It provides
incremental stability, robustness to disturbances, and entrainment to
periodic inputs, and it has been applied to port-Hamiltonian systems for
tracking~\citep{AY-MJY:17,AY-MJY:24}, for time-varying
systems~\citep{NB-RO-AP:19}, and in connection with differential
passivity~\citep{MS-BM-YLG:24}.  In most applications the cost, or
Hamiltonian, is uncertain, time-varying, or known only through bounds on
its curvature.  We therefore ask for \emph{absolute contractivity}: a
single constant metric $P\succ0$ that certifies contraction
of~\eqref{eq:wg} with rate $\eta$ for every cost in the class, in
analogy with absolute stability~\citep{HKK:02}.  Since the gradient of a
strongly convex and smooth function is an incrementally sector-bounded
nonlinearity~\citep{YN:04,LL-BR-AP:16}, system~\eqref{eq:wg} is a Lur'e
system, and the methods of incremental multipliers and integral quadratic
constraints apply~\citep{AM-AR:97,LDA-MC:13,LL-BR-AP:16}.

\emph{Prior work.}
For constant $F$, \citet{AY-MJY:17} gave a sufficient condition for contraction of~\eqref{eq:wg}, and \citet{NB-RO-AP:19} improved it to a linear matrix inequality (LMI), also for time-varying weights.
\citet{NB-RO-AP:19} also showed that a Hurwitz weight and a strongly convex Hamiltonian do not suffice for contraction when both vary in time.
Four questions remain.
Is the LMI necessary?
What is the optimal certified rate?
Which spectra of $F$ admit a common metric?
What are the optimal metrics for the physically relevant weights?

\emph{Contributions.}  We answer these questions for constant weights.
\begin{enumerate}
\item \emph{Exact rate certificates} (Theorem~\ref{thm:exact}).
  We give a form of the LMI of \citet{NB-RO-AP:19} in which the rate appears explicitly, and prove that it is necessary, not only sufficient: a metric certifies a given rate for every cost in the class if and only if it satisfies this LMI.
  Hence, bisection on the rate computes the optimal rate $\eta^*(F)$ without conservatism.
\item \emph{Frequency-domain characterization}
  (Proposition~\ref{thm:frequency}) of the optimal rate $\eta^*(F)$, through
  the bounded real lemma.
\item \emph{Spectral obstruction} (Proposition~\ref{prop:eig}).
  A common metric exists only if the eigenvalues of $F$ lie in a sector whose half-angle $\arctan\bigl(2\sqrt{\nu\ell}/(\ell-\nu)\bigr)$ shrinks as the condition number $\ell/\nu$ grows.
  This holds even for dissipative Hamiltonian weights with $R\succ0$, for which every quadratic cost yields a Hurwitz linear system.
\item \emph{Optimal metrics in closed form} (Theorem~\ref{thm:normal},
  Corollaries~\ref{cor:symmetric}, \ref{cor:hamiltonian}, and~\ref{cor:rotation}) for normal,
  symmetric, and commuting dissipative Hamiltonian weights.  For $F=J-I_n$,
  the optimal rate
  $\frac12\bigl((\ell+\nu)-(\ell-\nu)\sqrt{1+\|J\|_2^2}\bigr)$ shows that
  the interconnection matrix strictly lowers the rate certified uniformly over the class.
\item \emph{Examples and extensions} (Examples~\ref{exa:mechanical}, \ref{exa:spectra_mechanical}, and~\ref{exa:spectra_circuit}, Remarks~\ref{rem:tv} and~\ref{rem:hessian}).
  A mechanical system with momentum damping, whose weight is nonnormal, illustrates that the optimal rate is given by the proposed LMI and that the optimal rate is strictly below the spectral bound.
  A lossy LC circuit exemplifies a case where the optimal rate is given in closed form.
  A common metric extends to time-varying Hamiltonians and inputs, whereas the Hessian of a quadratic cost, as a cost-dependent metric, certifies a better rate only for that cost.
\end{enumerate}

\emph{Organization.}
Section~\ref{sec:prelim} reviews contraction, incremental multipliers, and the absolute contractivity lemma for Lur'e systems.
Section~\ref{sec:main} contains the main results, and Section~\ref{sec:conclusion} concludes the paper.

\emph{Notation.}
Denote the set of real and complex numbers by $\real$ and $\complex$, respectively.
Let $\imag$ be the imaginary unit.
Let $I_n$ be the $n\times n$ identity matrix.
For a complex vector $z\in\complex^n$, $z^{\mathsf H}$ denotes its conjugate transpose.
For scalars or vectors $a$ and $b$, $[a;b]\coloneqq\bigl[\begin{smallmatrix}a\\b\end{smallmatrix}\bigr]$ denotes their vertical concatenation.
For a symmetric matrix $P$, $\lmin(P)$ denotes its smallest eigenvalue, and $P\succ0$ and $P\succeq0$ denote positive definiteness and positive semidefiniteness, respectively.
Let $\|x\|_P\coloneqq (x^\top Px)^{1/2}$ be the norm induced by $P\succ0$, let $\|z\|_2\coloneqq(z^{\mathsf H}z)^{1/2}$ be the Euclidean norm of $z\in\complex^n$, and let $\|A\|_2$ be the induced norm of a matrix $A$, i.e., its largest singular value.
For a differentiable function $\mcH\colon\real^n\to\real$, $\grad\mcH\colon\real^n\to\real^n$ denotes its gradient function.
With $0<\nu<\ell$, let $\mcS_{\nu,\ell}$ be the set of all $\nu$-strongly convex and $\ell$-smooth differentiable functions from $\real^n$ to $\real$.

\section{Preliminaries}\label{sec:prelim}

\emph{Contraction.}
A continuous vector field $f$ is \emph{strongly infinitesimally contracting} with rate $\eta>0$ with respect to $\|\cdot\|_P$ if $(x-y)^\top P\bigl(f(x)-f(y)\bigr)\leq-\eta\|x-y\|_P^2$ for all $x,y$.
Then any two solutions satisfy $\|x(t)-y(t)\|_P\leq\mathrm{e}^{-\eta t}\|x(0)-y(0)\|_P$~\citep{WL-JJES:98}.

\emph{Incremental multipliers.}
A map $\map\Psi{\real^m}{\real^m}$ is \emph{described by an incremental multiplier} $M=M^\top\in\real^{2m\times2m}$ if, for all $y_1,y_2\in\real^m$,
\begin{equation}\label{eq:imm}
  \begin{bmatrix} y_1-y_2\\ \Psi(y_1)-\Psi(y_2)\end{bmatrix}^\top M
  \begin{bmatrix} y_1-y_2\\ \Psi(y_1)-\Psi(y_2)\end{bmatrix}\geq0.
\end{equation}

The next fact is well known~\citep{YN:04,LL-BR-AP:16}.
\begin{lem}[Gradient multiplier]\label{lem:grad}
  If $\mcH\in\mcS_{\nu,\ell}$, then $\grad\mcH$ is described by
  \begin{equation}\label{eq:Mgrad}
    M_{\nu,\ell}\coloneqq \begin{bmatrix}-2\nu\ell I_n&(\ell+\nu)I_n\\(\ell+\nu)I_n&-2I_n\end{bmatrix}.
  \end{equation}
\end{lem}

\emph{Absolute contractivity.}
Consider the Lur'e system
\begin{equation}\label{eq:lure}
  \dot x=Ax+B\Psi(Cx),
\end{equation}
with $A\in\real^{n\times n}$, $B\in\real^{n\times m}$, $C\in\real^{m\times n}$ and a continuous nonlinearity $\Psi$.
An incremental multiplier $M$ is \emph{realizable along $C$ by a set $\mcN$} if, for any $\Delta x \in \real^n,\Delta u\in\real^m$ satisfying $[C\Delta x;\Delta u]^\top M[C\Delta x;\Delta u]\geq0$, there exist $x_1,x_2\in\real^n$ and $\Psi\in\mcN$ such that $\Delta x=x_1-x_2$ and $\Delta u=\Psi(Cx_1)-\Psi(Cx_2)$.
The next result is essentially known~\citep{LDA-MC:13,LL-BR-AP:16}.

\begin{lem}[Absolute contractivity]\label{lem:lure}
  Consider the Lur'e system~\eqref{eq:lure}.
  Let $P\succ0$, $\eta>0$, and $M=M^\top\in\real^{2m\times2m}$.
  \begin{enumerate}
  \item[(i)] If there exists $\lambda\geq0$ such that
    \begin{equation}\label{eq:lure-lmi}
      \begin{bmatrix}PA+A^\top P+2\eta P&PB\\B^\top P&0\end{bmatrix}
      +\lambda T^\top MT\preceq0,
    \end{equation}
    with $T\coloneqq \operatorname{blkdiag}(C,I_m)$, then~\eqref{eq:lure} is strongly infinitesimally contracting with rate $\eta$ with respect to $\|\cdot\|_P$ for every continuous $\Psi$ described by $M$.
  \item[(ii)] Let $\mcN$ be a set of continuous maps described by $M$.
    Assume that $B\neq0$, that $[Cx_0;u_0]^\top M[Cx_0;u_0]>0$ for some $x_0,u_0$, and that $M$ is realizable along $C$ by $\mcN$.
    If~\eqref{eq:lure} is strongly infinitesimally contracting with rate $\eta$ with respect to $\|\cdot\|_P$ for every $\Psi\in\mcN$, then~\eqref{eq:lure-lmi} holds for some $\lambda>0$.
  \end{enumerate}
\end{lem}

\begin{pf*}{Proof (sketch).}
  Let $q_0\coloneqq 2\Delta x^\top P(A\Delta x+B\Delta u)+2\eta\|\Delta x\|_P^2$ and $q_1\coloneqq [C\Delta x;\Delta u]^\top M[C\Delta x;\Delta u]$.
  Contraction with rate $\eta$ for a given $\Psi$ means $q_0\leq0$ on the increment pairs generated by $\Psi$, which satisfy $q_1\geq0$.
  (i)~Inequality~\eqref{eq:lure-lmi} gives $q_0+\lambda q_1\leq0$, hence $q_0\leq0$ where $q_1\geq0$.
  (ii)~By realizability, $q_0\leq0$ on all of $\{q_1\geq0\}$.
  Strict feasibility and the S-Lemma~\citep{IP-TT:07} give $\lambda\geq0$ with $q_0+\lambda q_1\leq0$, which is~\eqref{eq:lure-lmi}; $B\neq0$ implies $\lambda\neq0$, since $\lambda=0$ would give $PB=0$.
  \qed
\end{pf*}

The sufficiency statement~(i) is classical in spirit.
The converse~(ii) requires the realizability condition, as discussed in \citet{SC-LL:23} for absolute stability.
Realizability holds, for instance, for surjective $C$ and cocoercive nonlinearities; with several multipliers, the S-procedure is sufficient but not lossless in general~\citep{IP-TT:07}.
For the gradient class, realizability holds exactly, as in Appendix~\ref{sec:app-realizability}.

\section{Main results}\label{sec:main}

\subsection{Exact certificates for absolute contraction}

We say that $P\succ0$ \emph{certifies the absolute contraction rate} $\eta>0$ for the weight $F$ if the weighted gradient system~\eqref{eq:wg} is strongly infinitesimally contracting with rate $\eta$ with respect to $\|\cdot\|_P$ for every $\mcH\in\mcS_{\nu,\ell}$.
If some $P\succ0$ certifies some absolute rate $\eta>0$, we say that the weight $F$ allows \emph{absolute contraction}, and we define the \emph{optimal rate} by
\begin{equation}
  \label{eq:eta_star}
  \eta^*(F)\coloneqq \sup\{\eta\mid\text{some $P\succ0$ certifies the rate $\eta$}\}.
\end{equation}
Following (14) in \citet{NB-RO-AP:19}, let
\begin{align}
  \label{eq:alpha_gamma}
  \alpha \coloneqq \frac{\ell-\nu}{\ell+\nu}\in(0,1),\quad
  \gamma \coloneqq \frac{\ell+\nu}{2}.
\end{align}

\begin{thm}[Exact certificates]\label{thm:exact}
  Let $0<\nu<\ell$ and consider the weighted gradient dynamics~\eqref{eq:wg} with $F\neq0$ and $\mcH\in\mcS_{\nu,\ell}$.
  For a metric $P\succ0$ and a rate $\eta>0$, the following statements are equivalent:
  \begin{enumerate}
  \item[(i)] $P$ certifies the absolute rate $\eta$.
  \item[(ii)] There exists $t>0$ such that $\widehat P=tP$ satisfies
    \begin{align}\label{eq:lmi_sector}
      \begin{bmatrix}
        2 \eta \widehat P&\widehat PF\\
        F^\top\widehat P & 0
      \end{bmatrix}
      + M_{\nu,\ell}
      &\preceq0
      .
    \end{align}
  \end{enumerate}
\end{thm}

\begin{pf}
  Let $\mathcal N = \{ \nabla \mcH \mid \mcH\in\mcS_{\nu,\ell}\}$.
  Lemma~\ref{lem:grad} implies that $M_{\nu,\ell}$ describes $\mathcal N$, and Lemma~\ref{lem:realizability-gradients} shows that $M_{\nu,\ell}$ is realizable along $I_n$ by $\mathcal N$.
  Since $\nu<\ell$, an arbitrary nonzero vector $\Delta x\in\real^n$ satisfies
  \begin{equation*}
    [\Delta x; \tfrac{\nu+\ell}{2}\Delta x]^\top M_{\nu,\ell} [\Delta x; \tfrac{\nu+\ell}{2}\Delta x]
    = \tfrac{(\ell-\nu)^2}{2}\|\Delta x\|_2^2 > 0.
  \end{equation*}
  Lemma~\ref{lem:lure} with $A=0$, $B=F$, and $C=I_n$ shows the equivalence between~(i) and~(ii), where $t=1/\lambda$.
  \qed
\end{pf}

Bisection on the LMI~\eqref{eq:lmi_sector} computes the largest rate numerically.
Theorem~\ref{thm:exact} guarantees that this rate is the optimal absolute rate $\eta^*(F)$.

\begin{exmp}[Mechanical Hamiltonian system]\label{exa:mechanical}
  Let $\nu=1$, $\ell=2$, $F=J-R$, $J=\bigl[\begin{smallmatrix}0&1\\-1&0\end{smallmatrix}\bigr]$, and $R=\operatorname{diag}(0,2)$, which models a mechanical system with state $x=[q;p]$ and damping on the momentum.
  Bisection on the LMI~\eqref{eq:lmi_sector} gives the largest rate $0.586$, and Theorem~\ref{thm:exact} guarantees that $F$ allows no better rate for absolute contractivity.
  Indeed, the quadratic Hamiltonian $\frac12(q^2+2p^2)\in\mcS_{1,2}$ gives the overdamped linear system $\dot x=F\operatorname{diag}(1,2)x$, with decay rate $2-\sqrt2$, so that $\eta^*(F)\leq2-\sqrt2\approx0.586$.
\end{exmp}

\begin{rem}[Prior sufficient conditions]\label{rem:lure}
  Since the $(2,2)$ block of~\eqref{eq:lmi_sector} is $-2I_n\prec0$, taking its Schur complement, rescaling $\widehat P$ as $\widehat P/(\ell+\nu)$, and using $\nu\ell=\gamma^2(1-\alpha^2)$ show that~\eqref{eq:lmi_sector} is equivalent to
  \begin{align}
    \label{ineq:riccati}
    \widehat PF + F^\top\widehat P + \frac{2\eta}{\gamma}\widehat P + \widehat PFF^\top\widehat P + \alpha^2 I_n\preceq0.
  \end{align}
  Replacing the rate term $\frac{2\eta}{\gamma}\widehat P$ by $\eps I_n$, $\eps>0$, gives
  \begin{align}
    \label{ineq:riccati_eps}
    \widehat PF + F^\top\widehat P + \eps I_n + \widehat PFF^\top\widehat P + \alpha^2 I_n\preceq0,
  \end{align}
  which is the Schur complement of (15) in \citet[Proposition~3]{NB-RO-AP:19}; see also \citet[Remark~4]{NB-RO-AP:19}.
  While \citet[Proposition~3]{NB-RO-AP:19} only provides the sufficiency, Theorem~\ref{thm:exact} also establishes the necessity of \eqref{eq:lmi_sector} for the absolute contractivity.
\end{rem}

\subsection{Frequency-domain test and spectral obstruction}

\begin{lem}[Strict bounded real lemma]\label{lem:strict-bounded-real}
  Let $A\in\real^{n\times n}$, $B\in\real^{n\times m}$, and $C\in\real^{p\times n}$.
  There exists $P\succ0$ satisfying
  \begin{align}
    A^\top P+PA+PBB^\top P+C^\top C\prec0
  \end{align}
  if and only if $A$ is Hurwitz and
  \begin{align}
    \sup_{\omega\in\real}\bigl\|C(\imag\omega I_n-A)^{-1}B\bigr\|_2<1.
  \end{align}
\end{lem}

\begin{pf}
  The proof follows from \citet[Theorem~2.7 and its proof]{PPK-IRP-KZ:90}.
  \qed
\end{pf}

\begin{prop}[Frequency-domain test]\label{thm:frequency}
  Let $0<\nu<\ell$ and $\eta\geq0$ and consider the weighted gradient dynamics~\eqref{eq:wg} with costs $\mcH\in\mcS_{\nu,\ell}$ and weight $F$.
  Then $F$ allows absolute contraction with rate strictly larger than $\eta$ if and only if $F_\eta$ is Hurwitz and
  \begin{equation}\label{eq:hinf}
    \sup_{\omega\in\real}\bigl\|(\imag\omega I_n-F_\eta)^{-1}F\bigr\|_2<\frac1\alpha
  \end{equation}
  where $F_\eta\coloneqq F+\frac{2\eta}{\ell+\nu}I_n$.
  Hence, if $F$ allows absolute contraction, $\eta^*(F)$ in~\eqref{eq:eta_star} is the supremum of the $\eta$ passing this test.
\end{prop}

\begin{pf}
  By Theorem~\ref{thm:exact} and Remark~\ref{rem:lure}, a rate $\eta$ is certified if and only if~\eqref{ineq:riccati} holds for some $\widehat P\succ0$.
  Lowering the rate subtracts a positive definite term from \eqref{ineq:riccati}, yielding strict inequalities.
  By Lemma~\ref{lem:strict-bounded-real} with $A=F_\eta$, $B=F$, and $C=\alpha I_n$, the strict version of \eqref{ineq:riccati} admits a solution $\widehat P\succ0$ if and only if $F_\eta$ is Hurwitz and~\eqref{eq:hinf} holds.
  \qed
\end{pf}

We next give an explicit bound of the absolute contraction rate in terms of the eigenvalues $\lambda_1,\dots,\lambda_n$ of $F$.
With $\alpha$ and $\gamma$ in~\eqref{eq:alpha_gamma}, we define the \emph{spectral upper bound} on the rate by
\begin{equation}\label{eq:eta_bar}
  \bar{\eta}(F,\nu,\ell)\coloneqq\min_{j\in\until{n}}\bigl\{-\gamma\Re\lambda_j-\gamma \alpha |\lambda_j|\bigr\},
\end{equation}
which provides an upper bound on the achievable absolute contraction rate, as in the following proposition.

\begin{prop}[Spectral obstruction]\label{prop:eig}
  Let $0<\nu<\ell$ and consider the weighted gradient dynamics~\eqref{eq:wg} with costs $\mcH\in\mcS_{\nu,\ell}$.
  Denote the eigenvalues of $F$ by $\lambda_1,\dots,\lambda_n$.
  If $F$ allows absolute contraction with rate $\eta$, then $\eta\leq\bar{\eta}(F,\nu,\ell)$, where $\bar{\eta}(F,\nu,\ell)$ is defined in~\eqref{eq:eta_bar}.
  Moreover, every eigenvalue of $F$ lies in the sector
  \begin{align}
    \left\{\lambda\in\complex \ \middle |\ \Re\lambda<0,\;|\Im\lambda|<\frac{2\sqrt{\nu\ell}}{\ell-\nu}(-\Re\lambda)\right\}.
  \end{align}
\end{prop}

\begin{pf}
  Let $P\succ0$ certify the rate $\eta$, and let $Fz=\lambda z$ with $z\in\complex^n$ nonzero.
  By Theorem~\ref{thm:exact}, some $\widehat P\succ0$ satisfies~\eqref{eq:lmi_sector}.
  Since the matrix in~\eqref{eq:lmi_sector} is real and symmetric, pre-multiplying by $[z;qz]^{\mathsf H}$ and post-multiplying by $[z;qz]$ gives a scalar that is nonpositive for every $q\in\complex$.
  Since $Fz=\lambda z$, $\ell+\nu=2\gamma$, and $\nu\ell=\gamma^2(1-\alpha^2)$, this reads
  \[
    \bigl(\eta+\Re(q\lambda)\bigr)z^{\mathsf H}\widehat Pz\leq\bigl(|q-\gamma|^2-\gamma^2\alpha^2\bigr)\|z\|_2^2.
  \]
  For $q=\gamma(1+\alpha\mathrm{e}^{-\imag\theta})$ with $\lambda=|\lambda|\mathrm{e}^{\imag\theta}$, the right-hand side vanishes and $\Re(q\lambda)=\gamma\Re\lambda+\gamma\alpha|\lambda|$.
  Since $z^{\mathsf H}\widehat Pz>0$, we obtain
  \begin{align}\label{eq:eta_bound}
    \eta&\leq-\gamma\Re\lambda-\gamma\alpha|\lambda|.
  \end{align}
  Since $\lambda$ is an arbitrary eigenvalue, \eqref{eq:eta_bound} gives the upper bound on the rate.
  Since $\eta>0$, the right-hand side of \eqref{eq:eta_bound} is positive, which reads $(\ell-\nu)|\lambda|<(\ell+\nu)(-\Re\lambda)$ for all eigenvalues $\lambda$; squaring gives the sector.
  \qed
\end{pf}

\begin{rem}[Interpretation]\label{rem:interpretation}
  The first term of the minimum in~\eqref{eq:eta_bar} captures the dissipation by $F$ with the gain of the ``averaged Hessian'' $\gamma$, while the second term degrades the dissipation due to the uncertainty with the gain of the relative uncertainty $\alpha$.
\end{rem}

\begin{rem}[On spectral obstruction]
  The counterexample in \citet[Proposition~2]{NB-RO-AP:19} shows that $\dot x=F(t)\grad_x\mcH(t,x)$ need not be contracting even if $F(t)$ is uniformly Hurwitz and $\mcH(t,\cdot)\in\mcS_{\nu,\ell}$ for all $t$.
  Proposition~\ref{prop:eig} shows that, even for a constant weight, a Hurwitz $F$ does not suffice for absolute contraction: the eigenvalues of $F$ must lie in the sector about the negative real axis with half-angle $\arctan\bigl(2\sqrt{\nu\ell}/(\ell-\nu)\bigr)$, which is strictly smaller than $\pi/2$ and shrinks as the condition number $\ell/\nu$ grows.
\end{rem}

\subsection{Optimal rate and metrics in closed form}

\begin{thm}[Normal weights]\label{thm:normal}
  Let $0<\nu<\ell$ and consider the weighted gradient dynamics~\eqref{eq:wg} with costs $\mcH\in\mcS_{\nu,\ell}$ and a normal weight $F\in\real^{n\times n}$.
  Then $F$ allows absolute contraction if and only if $\bar{\eta}(F,\nu,\ell)$ in~\eqref{eq:eta_bar} is positive.
  In that case, the optimal rate $\eta^*(F)$ in~\eqref{eq:eta_star} is given by $\eta^*(F)=\bar{\eta}(F,\nu,\ell)$ and is certified by $P=(F^\top F)^{-1/2}$.
  If, in addition, $F+F^\top=2aI_n$ for some $a\in\real$, then the optimal rate is also certified by $P=I_n$.
\end{thm}

\begin{pf}
  The claim is invariant under orthogonal changes of coordinates, so let $F=\operatorname{blkdiag}(F_1,\dots,F_m)$ be in real normal form~\citep[Theorem~2.5.8]{RAH-CRJ:12}.
  Each block $F_j\in\real^{n_j\times n_j}$ is a scaled orthogonal matrix: $F_j/d_j$ is orthogonal and $F_j+F_j^\top=2a_jI_{n_j}$, where $d_j>0$ and $a_j$ are the modulus and the real part of its eigenvalues.
  Thus
  \begin{align}\label{eq:eta0}
    \bar{\eta}(F,\nu,\ell) = \min_j\{-\gamma(a_j+\alpha d_j)\}.
  \end{align}
  By Theorem~\ref{thm:exact} and Remark~\ref{rem:lure}, $P$ certifies a rate $\eta>0$ if $\widehat P=tP$ satisfies \eqref{ineq:riccati}.
  The metric $P=(F^\top F)^{-1/2}=\operatorname{blkdiag}(d_1^{-1}I_{n_1},\dots,d_m^{-1}I_{n_m})$ cancels the scaling: $PF$ is orthogonal, and $PF+F^\top P$ has blocks $2a_jd_j^{-1}I_{n_j}$.
  For $t=\alpha$, the left-hand side of~\eqref{ineq:riccati} thus has blocks $2\alpha d_j^{-1}(a_j+\alpha d_j+\eta/\gamma)I_{n_j}$, which are negative semidefinite for $\eta=\bar{\eta}(F,\nu,\ell)$ by~\eqref{eq:eta0}.
  Since $\bar{\eta}(F,\nu,\ell)>0$, the metric $P$ certifies $\bar{\eta}(F,\nu,\ell)$.

  If $F+F^\top=2aI_n$, then $a_j=a$ for all $j$, so the minimum in~\eqref{eq:eta0} is attained at $\max_jd_j=\|F\|_2$, that is, $\bar{\eta}(F,\nu,\ell)=-\gamma(a+\alpha\|F\|_2)$.
  For $\widehat P=tI_n$ with $t=\alpha/\|F\|_2$, since $FF^\top\preceq\|F\|_2^2I_n$, the left-hand side of~\eqref{ineq:riccati} is bounded above by $2\alpha\|F\|_2^{-1}(a+\alpha\|F\|_2+\eta/\gamma)I_n$, which vanishes for $\eta=\bar{\eta}(F,\nu,\ell)$.
  Thus Theorem~\ref{thm:exact} and Remark~\ref{rem:lure} imply that $I_n$ also certifies $\bar{\eta}(F,\nu,\ell)$.
  Proposition~\ref{prop:eig} shows that the rate $\bar{\eta}(F,\nu,\ell)$ is optimal and that no rate $\eta>0$ is certified if $\bar{\eta}(F,\nu,\ell)\leq0$.
  \qed
\end{pf}

\begin{cor}[Symmetric weights]\label{cor:symmetric}
  Let $0<\nu<\ell$ and consider the weighted gradient dynamics~\eqref{eq:wg} with costs $\mcH\in\mcS_{\nu,\ell}$ and a weight $F=F^\top\prec0$.
  Then $P=(-F)^{-1}$ certifies the optimal rate $\eta^*(F)$ in~\eqref{eq:eta_star}, which equals $\nu\lmin(-F)$.
  This metric gives contraction with this rate for every continuously differentiable $\nu$-strongly convex cost, $\ell$-smooth or not.
\end{cor}

\begin{pf}
  Since $PF=-I_n$, strong convexity gives
  \begin{align*}
    &(x-y)^\top P\bigl(F\grad\mcH(x)-F\grad\mcH(y)\bigr)\\
    &\qquad=-(x-y)^\top\bigl(\grad\mcH(x)-\grad\mcH(y)\bigr)\\
    &\qquad\leq-\nu\|x-y\|_2^2\leq-\nu\lmin(-F)\|x-y\|_P^2.
  \end{align*}
  The quadratic cost
  $\frac\nu2\|x\|_2^2$ gives the linear system $\dot x=\nu Fx$, with
  spectral abscissa $-\nu\lmin(-F)$, so that no metric certifies more. \qed
\end{pf}

\begin{cor}[Hamiltonian weights]\label{cor:hamiltonian}
  Let $0<\nu<\ell$ and consider the dissipative Hamiltonian system~\eqref{eq:wg} with $F=J-R$, $\mcH\in\mcS_{\nu,\ell}$, and $J,R\in\real^{n\times n}$ satisfying $J^\top=-J$, $R=R^\top\succ0$, and $JR=RJ$.
  Then $F$ is normal, and its eigenvalues are $-r_j\pm\imag\kappa_j$, where $r_j>0$ and $\pm\imag\kappa_j$ with $\kappa_j\geq0$ are eigenvalues of $R$ and $J$ with a common eigenvector.
  Moreover, $F$ allows absolute contraction if and only if $\kappa_j/r_j<2\sqrt{\nu\ell}/(\ell-\nu)$ for all $j$.
  In that case, the optimal rate $\eta^*(F)$ in~\eqref{eq:eta_star} is given by
  \begin{equation}\label{eq:ham-rate}
    \eta^*(J-R)=\frac12\min_j\Bigl((\ell+\nu)r_j-(\ell-\nu)\sqrt{r_j^2+\kappa_j^2}\Bigr)
  \end{equation}
  and is certified by $P=(R^2+J^\top J)^{-1/2}$.
\end{cor}

\begin{pf}
  Since $J^\top=-J$, $R=R^\top$, and $JR=RJ$, we have
  \begin{align}\label{eq:FtF}
    F^\top F &= F F^\top = R^2+J^\top J,
  \end{align}
  so $F$ is normal.
  Since $R$ and $J$ are normal and commute, they have a common basis of eigenvectors, and $Rz=r_jz$ and $Jz=\pm\imag\kappa_jz$ give $Fz=(-r_j\pm\imag\kappa_j)z$.
  Substituting these eigenvalues into~\eqref{eq:eta_bar} with $\gamma=(\ell+\nu)/2$ and $\gamma\alpha=(\ell-\nu)/2$ shows that $\bar{\eta}(F,\nu,\ell)$ equals the right-hand side of~\eqref{eq:ham-rate}, which is positive if and only if $\kappa_j/r_j<2\sqrt{\nu\ell}/(\ell-\nu)$ for all $j$.
  In that case, Theorem~\ref{thm:normal} gives~\eqref{eq:ham-rate}, and \eqref{eq:FtF} shows that $P=(R^2+J^\top J)^{-1/2}$ certifies the optimal rate.
  \qed
\end{pf}

\begin{cor}[Identity dissipation]\label{cor:rotation}
  Let $0<\nu<\ell$ and consider the dissipative Hamiltonian system~\eqref{eq:wg} with $F=J-I_n$, $\mcH\in\mcS_{\nu,\ell}$, and $J^\top=-J$.
  Then $F$ allows absolute contraction if and only if $\|J\|_2<2\sqrt{\nu\ell}/(\ell-\nu)$.
  In that case, the optimal rate $\eta^*(F)$ in~\eqref{eq:eta_star} is given by
  \begin{equation}\label{eq:rotation}
    \eta^*(J-I_n)=\frac12\Bigl((\ell+\nu)-(\ell-\nu)\sqrt{1+\|J\|_2^2}\Bigr)
  \end{equation}
  and is certified by $P=I_n$.
\end{cor}

\begin{pf}
  Since $J^\top=-J$, the weight $F$ is normal with $F+F^\top=-2I_n$, and its eigenvalues are $-1\pm\imag\kappa_j$, where $\pm\imag\kappa_j$ with $\kappa_j\geq0$ are the eigenvalues of $J$ and $\max_j\kappa_j=\|J\|_2$.
  Substituting these eigenvalues into~\eqref{eq:eta_bar} with $\gamma=(\ell+\nu)/2$ and $\gamma\alpha=(\ell-\nu)/2$ shows that $\bar{\eta}(F,\nu,\ell)$ equals the right-hand side of~\eqref{eq:rotation}, which is positive if and only if $\|J\|_2<2\sqrt{\nu\ell}/(\ell-\nu)$.
  In that case, Theorem~\ref{thm:normal} shows that $I_n$ certifies this rate.
  \qed
\end{pf}

\begin{figure}[t]
  \centering
  \includegraphics[width=\columnwidth]{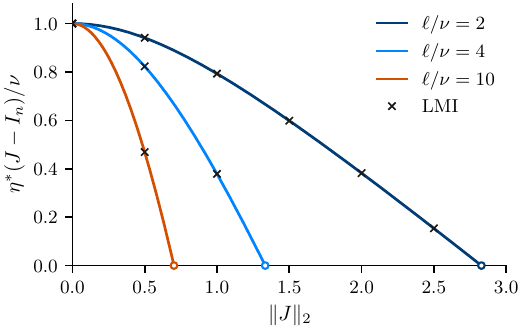}
  \caption{Optimal rate $\eta^*(J-I_n)/\nu$ of the dissipative
    Hamiltonian weight $J-I_n$ versus $\|J\|_2$, from~\eqref{eq:rotation},
    for three condition numbers $\ell/\nu$.  Circles mark the thresholds
    $\|J\|_2=2\sqrt{\nu\ell}/(\ell-\nu)$, beyond which no metric common to
    the class certifies contraction.  Crosses are optimal rates computed
    independently by bisection on the LMI~\eqref{eq:lmi_sector} for a planar
    rotation $J$.}
  \label{fig:rate}
\end{figure}

Formula~\eqref{eq:rotation}, plotted in Figure~\ref{fig:rate}, decreases in $\|J\|_2$ and equals the gradient-flow rate $\nu$ at $J=0$, indicating that a nonzero interconnection matrix strictly lowers the rate that can be certified uniformly over the Hamiltonians in $\mcS_{\nu,\ell}$.
This does not mean that rotation slows down a particular system; see Remark~\ref{rem:hessian}.

\begin{exmp}[Mechanical Hamiltonian system]\label{exa:spectra_mechanical}
  In the setting of Example~\ref{exa:mechanical}, $F$ is nonnormal, and Theorem~\ref{thm:normal} is not applicable.
  Indeed, both eigenvalues of $F$ are $-1$, and hence $\bar{\eta}(F,1,2)=1>2-\sqrt{2}= \eta^*(F)$, so the spectral bound is not attained for this nonnormal weight.
\end{exmp}

\begin{exmp}[Lossy LC circuit]\label{exa:spectra_circuit}
  Consider an inductor with flux $\varphi$ and series resistance $r>0$ in a loop with a capacitor with charge $q$ and shunt conductance $g>0$, with energies $\mcH_L(\varphi)$ and $\mcH_C(q)$.
  Kirchhoff's laws read
  \begin{align}
    \dot\varphi&=-r\frac{\mathrm{d}\mcH_L}{\mathrm{d}\varphi}(\varphi)-\frac{\mathrm{d}\mcH_C}{\mathrm{d}q}(q),\\
    \dot q&=\frac{\mathrm{d}\mcH_L}{\mathrm{d}\varphi}(\varphi)-g\frac{\mathrm{d}\mcH_C}{\mathrm{d}q}(q).
  \end{align}
  In the coordinates $x=[\varphi/\sqrt r;q/\sqrt g]$, this is~\eqref{eq:wg} with $\mcH(x)=\mcH_L(\sqrt rx_1)+\mcH_C(\sqrt gx_2)$ and $F=J-I_2$, where $J=(rg)^{-1/2}\bigl[\begin{smallmatrix}0&-1\\1&0\end{smallmatrix}\bigr]$.
  If $rg>(\ell-\nu)^2/(4\nu\ell)$, Corollary~\ref{cor:rotation} gives the optimal rate
  \begin{align}
    \eta^*(F)=\frac12\Bigl((\ell+\nu)-(\ell-\nu)\sqrt{1+(rg)^{-1}}\Bigr).
  \end{align}
  For $\nu=1$, $\ell=2$, and $rg=1$, $\eta^*(F)=(3-\sqrt2)/2\approx0.793$.
\end{exmp}

\subsection{Extensions and limitations}

\begin{rem}[Time-varying costs]\label{rem:tv}
  If $P$ certifies the absolute rate $\eta>0$, the same bound holds for
  $\dot x=F\grad_x\mcH(t,x)+u(t)$ whenever $\mcH(t,\cdot)\in\mcS_{\nu,\ell}$
  for all $t$ and the vector field is continuous in $t$: the input cancels
  between trajectories, and any two solutions with the same input satisfy
  $\|x(t)-y(t)\|_P\leq\mathrm{e}^{-\eta t}\|x(0)-y(0)\|_P$.  This is the property
  that tracking designs for port-Hamiltonian systems
  exploit~\citep{AY-MJY:17,NB-RO-AP:19}.  A time-dependent metric $P(t)$,
  instead, contributes $\dot P(t)$ to the inequality, and pointwise
  feasibility with unrelated metrics does not suffice.
\end{rem}

\begin{rem}[Cost-dependent metrics]\label{rem:hessian}
  For $\dot x=(J-I_n)\grad\mcH(x)$ with $J^\top=-J$, the state-dependent metric $Q(x)=\grad^2\mcH(x)$ cancels the rotation: $Q(J-I_n)Q+Q(J-I_n)^\top Q=-2Q^2$.
  For a three-times differentiable cost, the contraction condition becomes $\dot Q-2Q^2\preceq-2\eta Q$, with $\dot Q=D^3\mcH(x)[\dot x]$, as in \citet[(8)]{MS-BM-YLG:24}.
  For a quadratic cost, $Q$ is constant and certifies $\eta=\lmin(Q)$ for every $J$, which is no smaller than the rate in~\eqref{eq:rotation} at the expense of absoluteness.
\end{rem}

\section{Conclusions and future research}\label{sec:conclusion}

We have shown that, for weighted gradient dynamics and dissipative
Hamiltonian systems with constant weights, a common quadratic contraction
metric over the class of strongly convex and smooth costs is decided
exactly by one LMI.  The optimal rate has a frequency-domain
characterization and a spectral upper bound, which is attained with
explicit optimal metrics for normal, symmetric, and commuting dissipative
Hamiltonian weights.
The Lur'e viewpoint explains the exactness of the absolute contraction rate.

Several directions are open:
\begin{itemize}
\item \emph{State-modulated structure matrices} $J(x)$ and $R(x)$, as
  in~\citet{AY-MJY:24}, which lead to Lur'e systems with state-dependent
  gains and to multipliers for the products $F(x)\grad\mcH(x)$.
\item \emph{Closed-form optimal metrics for nonnormal weights}, and the
  design of the interconnection and damping matrices to maximize
  $\eta^*(J-R)$.
\item \emph{Structured cost classes}, such as separable costs, described
  by several or diagonal multipliers, where the S-procedure need not be
  lossless and realizability must be established case by case.
\item \emph{Ports}: incremental passivity and incremental
  $\mathcal{L}_2$-gain bounds for port-Hamiltonian systems with inputs and
  outputs, uniform over the Hamiltonian class.
\item \emph{Discrete time}: the same questions for optimization
  algorithms, which are discrete-time Lur'e
  systems~\citep{LL-BR-AP:16}, and for discretized port-Hamiltonian
  systems.
\end{itemize}

\appendix

\section{Proof of realizability}\label{sec:app-realizability}

\begin{lem}[Realizability by quadratics]\label{lem:realizability-quadratic}
  Let $0<\nu<\ell$ and define the set of quadratic costs as
  \begin{equation}\label{eq:quad}
    \mathcal{Q}_{\nu,\ell}\coloneqq\bigl\{x\mapsto\tfrac12x^\top Qx\bigm| Q=Q^\top,\ \nu I_n\preceq Q\preceq\ell I_n\bigr\}.
  \end{equation}
  The multiplier $M_{\nu,\ell}$ in~\eqref{eq:Mgrad} is realizable along $I_n$ by the set $\{\grad\mcH\mid\mcH\in\mathcal{Q}_{\nu,\ell}\}$.
\end{lem}

\begin{pf}
  Let $[\Delta x;\Delta u]^\top M_{\nu,\ell}[\Delta x;\Delta u]\geq0$, i.e., $(\Delta u-\nu\Delta x)^\top(\Delta u-\ell\Delta x)\leq0$.
  The case $d=n$, $N=1$ of \citet[Theorem~3.3]{NB-JMH-FG:24}, with $X=\Delta x$, $Y=\Delta u$, $\mu=\nu$, and $L=\ell$, gives a symmetric $Q$ with $\nu I_n\preceq Q\preceq\ell I_n$ and $Q\Delta x=\Delta u$.
  Then $\mcH(x)=\frac12x^\top Qx$, $x_1=\Delta x$, and $x_2=0$ satisfy $\grad\mcH(x_1)-\grad\mcH(x_2)=\Delta u$.
  \qed
\end{pf}

\begin{lem}[Realizability by $\mcS_{\nu,\ell}$]\label{lem:realizability-gradients}
  Let $0<\nu<\ell$.
  The multiplier $M_{\nu,\ell}$ in~\eqref{eq:Mgrad} is realizable along $I_n$ by the set $\{\grad\mcH\mid\mcH\in\mcS_{\nu,\ell}\}$.
\end{lem}

\begin{pf}
  Since $\mathcal{Q}_{\nu,\ell}$ in~\eqref{eq:quad} is a subset of $\mcS_{\nu,\ell}$, Lemma~\ref{lem:realizability-quadratic} gives the claim.
  \qed
\end{pf}

\bibliography{alias,Main,FB,New}

\end{document}